\PassOptionsToPackage{sort&compress}{natbib}
\documentclass[preprint,12pt,3p]{elsarticle}
\journal{Journal of Combinatorial Theory, Series A}
\usepackage[T1]{fontenc}
\usepackage[utf8]{inputenc}
\usepackage{lmodern,amsmath,amssymb,amsthm,mathtools,booktabs,microtype}
\usepackage{tikz}
\usepackage[hidelinks]{hyperref}
\hypersetup{pdftitle={Spin recurrences and the asymptotic growth of Condorcet domains},
pdfauthor={Alexander Karpov, Klas Markström, Pavlos Moros, Søren Riis, and Bei Zhou}}
\newtheorem{theorem}{Theorem}[section]
\newtheorem{lemma}[theorem]{Lemma}
\newtheorem{proposition}[theorem]{Proposition}
\newtheorem{corollary}[theorem]{Corollary}
\theoremstyle{definition}
\newtheorem{definition}[theorem]{Definition}
\newtheorem{remark}[theorem]{Remark}

\newcommand{\sh}{\mathbin{\amalg}}
\newcommand{\D}{\mathcal{D}}
\newcommand{\Lin}{\mathcal{L}}
\newcommand{\JoinOp}{\mathcal{J}}
\begin{document}
\nocite{*}
\begin{frontmatter}
\title{Spin recurrences and the asymptotic growth of Condorcet domains}

\author[hse]{Alexander Karpov\tnoteref{t1}}
\author[umea]{Klas Markstr\"om}
\author[ir]{Pavlos Moros}
\author[qmul]{S{\o}ren Riis}
\author[imperial]{Bei~Zhou\corref{cor}}
\ead{bei.zhou@imperial.ac.uk}
\cortext[cor]{Corresponding author.}
\tnotetext[t1]{Authors are listed in alphabetical order.}

\affiliation[hse]{organization={HSE University}, city={Moscow}, country={Russia}}
\affiliation[umea]{organization={Ume{\aa} University}, city={Ume{\aa}}, country={Sweden}}
\affiliation[ir]{organization={Independent researcher}, city={San Francisco}, country={United States}}
\affiliation[qmul]{organization={Queen Mary University of London}, city={London}, country={United Kingdom}}
\affiliation[imperial]{organization={Imperial College London}, city={London}, country={United Kingdom}}

\begin{abstract}
A Condorcet domain is a nonempty set of linear orders on a finite set of alternatives on which pairwise majority voting always produces a transitive relation for every odd-voter profile.  In this paper we construct a family of maximal Condorcet domains with a new structure related to merge sorting. 

We construct our basic Condorcet domains from ordered full binary trees on $n\ge1$ leaves equipped with a binary leaf labelling, called a spin assignment.  Every tree and spin assignment yields a unitary, inclusion-maximal coherent domain; it is ample for $n\ge2$ and copious for $n\ge3$. 

For balanced trees with alternating
leaf spins, the domain size satisfies $d_n\sim A\Lambda^n$ as $n$ tends to infinity through powers of two, where  $A=0.237614467598\ldots$ and $\Lambda=2.234880316362\ldots$. We prove this asymptotic formula and certify rational enclosures for both constants. Joining balanced domains of different sizes yields, for every number of alternatives $n\ge 1$, a coherent Condorcet domain of size at least $0.2029\,\Lambda^n$, improving the known exponential lower bound for the maximum size of Condorcet domains.
\end{abstract}

\end{frontmatter}

\section{Introduction}\label{sec:intro}
Pairwise majority voting can produce cyclic social preferences even when
every voter submits a linear preference order over the alternatives. A
\emph{Condorcet domain} is a nonempty set of linear orders with the
property that, for every preference profile with an odd number of voters
chosen from the domain, the pairwise majority relation is transitive and
therefore a linear order. Determining the maximum cardinality $f(n)$ of
a Condorcet domain on $n$ alternatives is a longstanding open problem in
mathematical social choice theory and enumerative combinatorics,
surveyed by Kim, Roush, and Intriligator~\cite{KRI92},
Monjardet~\cite{Monjardet09}, and Puppe and Slinko~\cite{PS24,PS26}.

Black's classical single-peaked domain relative to a fixed societal axis
contains $2^{n-1}$ linear orders~\cite{Black48}. Abello and
Johnson~\cite{AJ84} constructed Condorcet domains of size
$3\cdot 2^{n-2}-4$ for $n>4$, exceeding the single-peaked count. At the upper end, Raz~\cite{Raz00} established an exponential
upper bound $f(n)\le C^n$ for an absolute constant $C$, confirming that
the maximum grows on an exponential scale even without structural
restrictions.

Sen's value-restriction theorem~\cite{Sen66} shows that imposing a
\emph{never condition} on every triple of alternatives suffices to
guarantee transitivity of majority rule. Using this framework,
Fishburn~\cite{Fishburn96} introduced his \emph{alternating scheme}
along a fixed societal axis, forbidding the middle alternative of each
triple from ranking first or last according to its parity. Galambos and
Reiner~\cite{GR08} obtained an exact closed-form formula for
the cardinality of the resulting Fishburn domain and showed that it is
asymptotic to $n2^{n-3}$. Fishburn's \emph{replacement scheme}
yields an exponential growth rate strictly exceeding~$2$~\cite{Fishburn96}. More recently, Karpov and
Slinko~\cite{KS23} introduced a concatenation--shuffle product for
combining domains on disjoint sets of alternatives, obtaining new
exponential lower bounds for both peak-pit and unrestricted Condorcet
domains.

Within the class of peak-pit domains, the \emph{coherent} Condorcet
domains were introduced in~\cite{KMRZ25}: a domain
is coherent if it admits a societal axis on which every triple satisfies
either $1N3$ (its leftmost alternative in axis order is never ranked
last) or $3N1$ (its rightmost alternative is never ranked first). Within
this class, the odd set-alternating scheme yields domains of size
$\Omega\bigl((\sqrt{2+2\sqrt2})^n\bigr)$ with base
$\sqrt{2+2\sqrt2}=2.19736\ldots$~\cite{KMRZ25}.
Subsequent inductive search combined with Fishburn's
replacement scheme raised the best known lower bound for the
unrestricted maximum $f(n)$ to
$\Omega(2.198139^n)$~\cite{KMRZ26}. In the present paper we
establish the bound $0.2029\,\Lambda^n$ with $\Lambda=2.23488\ldots$ for
every $n$, already within the coherent class. For small $n$, exact
enumeration is known: Akello-Egwel et al.~\cite{Seven25} enumerated all maximal
Condorcet domains for $n\le 7$, and Leedham-Green, Markstr\"om, and
Riis~\cite{LMR24} proved that $f(8)=224$, attained by a
unique domain up to isomorphism, whereas our balanced domain on eight
alternatives has size~$168$.

In this paper, we attach binary spins (or colours) to the leaves of an ordered
full binary tree and assign a never condition to each triple at the
lowest common ancestor of its leaves, according to whether the two
alternatives lying in the same child subtree carry equal or opposite
spins. Our main results are the following, where, for $n$ a power of
two, $D_n$ denotes the spin domain of the balanced tree on $n$ leaves
with alternating leaf spins, and $d_n=|D_n|$.

\begin{theorem}\label{thm:main}
\begin{enumerate}
\item[(i)] For every ordered full binary tree on $n\ge1$ leaves and every
binary leaf-spin assignment, the spin domain is a unitary,
inclusion-maximal coherent Condorcet domain; it is ample for $n\ge2$ and
copious for $n\ge3$.
\item[(ii)] There are constants $A=0.237614467598\ldots$ and
$\Lambda=2.234880316362\ldots$ such that $d_n\sim A\Lambda^n$ as
$n\to\infty$ through powers of two.
\item[(iii)] For every integer $n\ge1$ there is a spin domain, and hence a coherent Condorcet domain, on $n$ alternatives of size at least $0.2029\,\Lambda^n$.
\end{enumerate}
\end{theorem}
All three parts of Theorem~\ref{thm:main}, including the certified
numerical bounds, have been formalised and verified in Lean~4.

Let $d'_n$ be the size of the balanced domain obtained by flipping the spins of leaves $1$ and $n$. For dyadic $n\ge 2$, deleting these labels leaves the same interior orders as in $D_n$. Putting $1$ first and $n$ last extends each such order to both domains, and each has at most $n(n-1)$ extensions in either domain. Thus the dyadic exponential growth rate is still $\Lambda$. At $n=4$ the flip gives $9$ orders instead of $8$. A longer version of the proof of Theorem~\ref{thm:main} shows that the resulting domains grow as $d'_n\approx A'\Lambda^n$ with $A'\approx 0.30484$. We leave the longer proof out, but include it in our Lean formalization.

In~\cite{Fishburn02}, Fishburn conjectured that the maximum size $f(n)$ of a Condorcet domain on $n$ alternatives satisfies $f(n+m)\le f(n+1)f(m+1)$ and noted that this would give the upper bound $f(n)<2.591^{n-2}$. This value is below the published upper bounds, though we believe that the growth rate of $f(n)$ may be closer to our lower bound.   In \cite{Seven25} the authors posed the problem of determining if the asymptotic growth rate is $\sqrt{5}\approx2.236$. Our lower bound is compatible with this value and lies about $0.0012$ below it.

Part~(i) is Theorem~\ref{thm:maximal}, proved in
Section~\ref{sec:spin}: all four permitted orders are realised on every triple, so adjoining any further linear order creates a three-voter
Condorcet cycle. That section also contains the boundary shuffle rule
(Lemma~\ref{lem:shuffle}): at each internal node, the permitted merges
of a left and a right order interleave only a monochromatic increasing
suffix of the left order with a monochromatic increasing prefix of the
right order. Section~\ref{sec:alternating} introduces the balanced
alternating domains $D_n$. Section~\ref{sec:pure-asymptotic} derives an
exact matrix recurrence for the joint distribution of the lengths of
these two boundary segments in $D_n$
(Proposition~\ref{prop:recurrence}) and proves part~(ii), with certified
rational enclosures for $A$ and $\Lambda$, by analysing the normalised
recurrence in a weighted $\ell^1$ norm
(Theorem~\ref{thm:pure-asymptotic}). Section~\ref{sec:consequences}
proves part~(iii) by joining balanced alternating domains according to the binary expansion of the number of alternatives
(Theorem~\ref{thm:all-integers}), compares the domain sizes with known constructions, and records open problems.

\subsection{Preliminaries and a majority criterion}\label{sec:prelim}
For a positive integer $n$, write $[n]=\{1,\ldots,n\}$. Let $X$ be a
finite set of \emph{alternatives} and let $\Lin(X)$ denote the set of
all linear orders on $X$. We represent a linear order $\pi\in\Lin(X)$ as
a word $x_1 x_2\cdots x_{|X|}$ listing the alternatives from most
preferred (first) to least preferred (last). For $Y\subseteq X$, let
$\pi|_Y\in\Lin(Y)$ denote the restriction of $\pi$ to $Y$, and for a
subset (or \emph{domain}) $D\subseteq\Lin(X)$, write
$D|_Y=\{\pi|_Y:\pi\in D\}$. Two domains on sets of the same cardinality
are \emph{isomorphic} if one is obtained from the other by relabelling
the alternatives.

A \emph{profile} in $D$ is a finite list of linear orders from $D$, with
repetitions permitted. Throughout, we consider profiles with an odd
number of voters, so that the pairwise majority relation $\succ$ (where
$x\succ y$ if strictly more than half of the voters rank $x$ above $y$)
is a tournament on $X$. A nonempty domain $D\subseteq\Lin(X)$ is a
\emph{Condorcet domain} if $\succ$ is transitive (equivalently, acyclic)
for every odd-voter profile in $D$. A Condorcet domain $D\subseteq\Lin(X)$
is \emph{inclusion-maximal} (or simply \emph{maximal}) if no Condorcet
domain on $X$ strictly contains~$D$.

Fix a reference linear order on $X$, called a \emph{societal axis} and
written $<$. A domain $D\subseteq\Lin([n])$ is \emph{unitary} (with
respect to the standard axis $1<2<\cdots<n$) if it contains the
increasing order $12\cdots n$. On any triple $a<b<c$, Fishburn's
\emph{never-condition} notation $iNj$ ($i,j\in\{1,2,3\}$) stipulates
that the $i$-th alternative of the triple in axis order never occupies
the $j$-th position in any restricted order of $D|_{\{a,b,c\}}$. In
particular, $1N3$ forbids $a$ from ranking last (a \emph{never-bottom}
condition), while $3N1$ forbids $c$ from ranking first (a
\emph{never-top} condition); note that the indices $i$ and $j$ always
refer to positions within the triple rather than to global labels.

A domain is \emph{ample} if its restriction to every pair of alternatives has size~$2$, and \emph{copious} if its restriction to every triple of alternatives has size~$4$~\cite{Slinko19}.

A domain $D\subseteq\Lin(X)$ is \emph{peak-pit} if every triple of
alternatives satisfies a never-top or never-bottom condition (that is, some alternative of the triple never ranks first or never ranks last), and \emph{coherent} if there exists a societal axis relative
to which every triple satisfies $1N3$ or $3N1$~\cite{KMRZ25}. Note that every coherent domain is peak-pit. For further background on these domain classes and their composition operations, see Monjardet~\cite{Monjardet09} and Puppe and Slinko~\cite{PS24} (see also~\cite[Chapters~4--6]{PS26}).

The following lemma is the never-top/never-bottom case of Sen's
value-restriction theorem~\cite{Sen66}.
\begin{lemma}[Never-top and never-bottom conditions]\label{lem:majority}
Every nonempty domain $D\subseteq\Lin(X)$ in which every triple of
alternatives satisfies a never-top or never-bottom condition is a
Condorcet domain.
\end{lemma}

\section{Spin domains and inclusion-maximality}\label{sec:spin}
\subsection{The construction}\label{sec:construction}
Let $T$ be an ordered full binary tree on $n\ge 1$ leaves, meaning that
each internal node has an ordered pair of children (a left child and a
right child) and the leaves are bijectively labelled by the
alternatives. Taking the planar left-to-right leaf order as our societal
axis and relabelling the leaves $1,\ldots,n$ accordingly (or,
equivalently, requiring the planar leaf order to agree with a
preassigned axis), the leaf set of every subtree forms a contiguous
interval of $[n]$. In particular, at every internal node the left and
right child leaf sets form adjacent intervals $A<B$, where $A<B$ means
that every alternative in $A$ precedes every alternative in $B$ in axis
order. No balance assumption on $T$ is imposed. Let
$\sigma\colon[n]\to\{0,1\}$ assign a binary \emph{spin} (equivalently,
\emph{colour}) to each leaf.

\begin{definition}[Spin domain]\label{def:spin}
Given an ordered full binary tree $T$ on $[n]$ and a leaf-spin
assignment $\sigma\colon[n]\to\{0,1\}$, assign never conditions to all
triples of $[n]$ recursively as follows. At an internal node with child
leaf sets $A<B$, call a pair or triple of $A\cup B$ \emph{crossing} if
it meets both $A$ and $B$. Retain all conditions assigned within $A$ and
within $B$, and assign to each crossing triple the condition given by
\begin{equation}\label{eq:rules}
\begin{array}{c|cc}
 &\text{paired spins equal}&\text{paired spins different}\\\hline
 a<b\in A,\ c\in B&1N3&3N1\\
 a\in A,\ b<c\in B&3N1&1N3,
\end{array}
\end{equation}
where the \emph{paired} alternatives are the two elements lying in the
same child ($a,b\in A$ in the first row, and $b,c\in B$ in the second).
The \emph{spin domain} $\D(T,\sigma)\subseteq\Lin([n])$ consists of
\emph{all} linear orders satisfying these conditions. When $n=1$, the
singleton leaf carries its unique linear order.
\end{definition}

Every triple $a<b<c$ receives its condition at the lowest common
ancestor of its three leaves in $T$, where two of the leaves lie in one
child interval and the third lies in the other. Hence every triple
receives exactly one never condition, either $1N3$ or $3N1$. The
increasing order satisfies both conditions on every triple, so
$\D(T,\sigma)$ is unitary, and Lemma~\ref{lem:majority} makes it a
coherent Condorcet domain. Only leaves carry spins, and complementing
every spin leaves all conditions in~\eqref{eq:rules}, and therefore
$\D(T,\sigma)$, unchanged.

\begin{figure}[htbp]
\centering
\begin{tikzpicture}[x=1cm,y=1cm,
 box/.style={draw,rounded corners,fill=white,inner sep=4pt,font=\small},
 zero/.style={draw,circle,fill=blue!12,minimum size=6mm,inner sep=1pt},
 one/.style={draw,circle,fill=orange!20,minimum size=6mm,inner sep=1pt}]
\node[box](r) at(0,0){$D_{[1,8]}$};
\node[box](a) at(-3,-.85){$D_{[1,4]}$};
\node[box](b) at(3,-.85){$D_{[5,8]}$};
\node[box](p1) at(-4.5,-1.7){$D_{[1,2]}$};
\node[box](p2) at(-1.5,-1.7){$D_{[3,4]}$};
\node[box](p3) at(1.5,-1.7){$D_{[5,6]}$};
\node[box](p4) at(4.5,-1.7){$D_{[7,8]}$};
\foreach \i/\x in {1/-5.25,2/-3.75,3/-2.25,4/-.75,5/.75,6/2.25,7/3.75,8/5.25}{
 \ifodd\i
  \node[zero](l\i) at(\x,-2.55){$\i$};
  \node at(\x,-3){\scriptsize$\sigma=0$};
 \else
  \node[one](l\i) at(\x,-2.55){$\i$};
  \node at(\x,-3){\scriptsize$\sigma=1$};
 \fi}
\foreach \u/\v in {r/a,r/b,a/p1,a/p2,b/p3,b/p4,p1/l1,p1/l2,p2/l3,p2/l4,p3/l5,p3/l6,p4/l7,p4/l8}
 \draw(\u)--(\v);
\end{tikzpicture}
\caption{A balanced binary tree on eight alternatives with alternating
leaf spins. Each internal node combines its two child domains via
$\JoinOp$; only leaves carry spins.}
\label{fig:tree}
\end{figure}
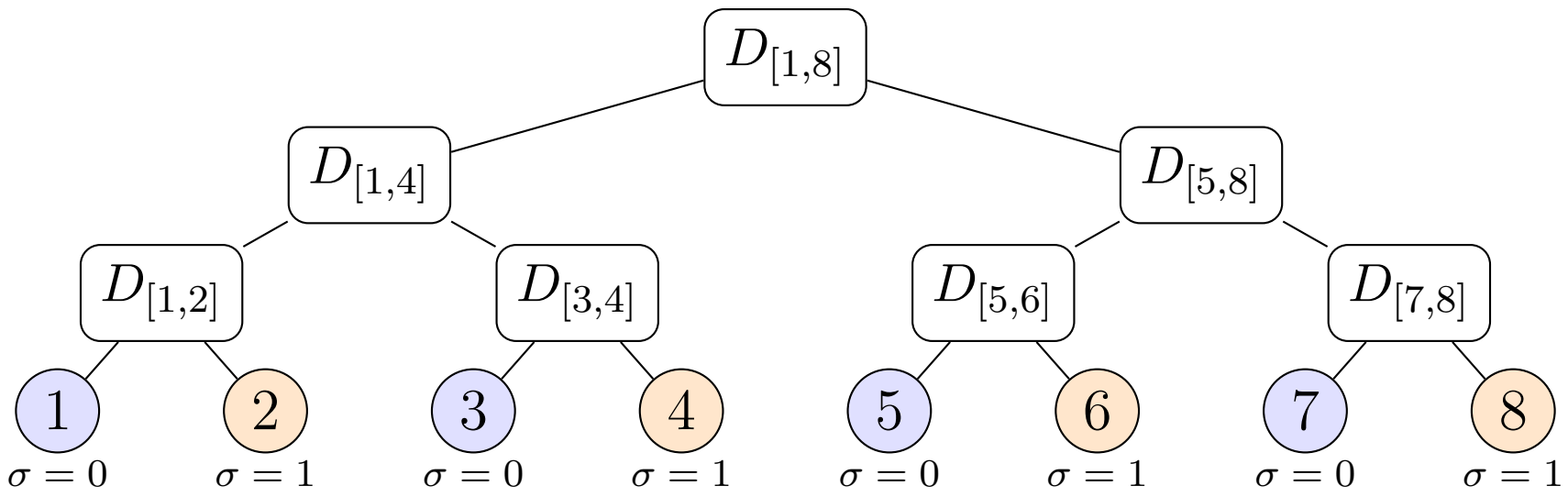

For later use, given adjacent coloured sets $A<B$ (with a fixed binary
spin assignment on $A\cup B$) and domains $D_A\subseteq\Lin(A)$ and
$D_B\subseteq\Lin(B)$, define their \emph{spin join}
$\JoinOp(D_A,D_B)\subseteq\Lin(A\cup B)$ to be the set of all linear
orders $\pi\in\Lin(A\cup B)$ such that $\pi|_A\in D_A$,
$\pi|_B\in D_B$, and $\pi$ satisfies~\eqref{eq:rules} on every crossing
triple. By construction, if $T$ has left and right subtrees $T_A$ and
$T_B$ with leaf sets $A<B$, then
$\D(T,\sigma)=\JoinOp\bigl(\D(T_A,\sigma|_A),\D(T_B,\sigma|_B)\bigr)$.
The join $\JoinOp(D_A,D_B)$ contains every forward concatenation
$\alpha\beta$ with $\alpha\in D_A$ and $\beta\in D_B$, since placing all
of $A$ before all of $B$ satisfies both $1N3$ and $3N1$ on every
crossing triple. In particular, every order in the spin domain of a
subtree of $T$ extends to an order in $\D(T,\sigma)$ by successively
concatenating with the increasing order on each sibling subtree, in
left-to-right order, along the path to the root. Figure~\ref{fig:tree}
illustrates this recursive join structure on an eight-leaf balanced tree
with alternating leaf spins.

\subsection{The boundary shuffle rule and crossing witnesses}\label{sec:witnesses}
For two disjoint lists $U$ and $V$, write $U\sh V$ for the set of all
\emph{shuffles} (interleavings) of $U$ and $V$ that preserve the
internal order of each list. For any subset $Y\subseteq[n]$, let
$Y^{\uparrow}$ denote the list of elements of $Y$ in increasing axis
order. A \emph{colour chain} in $Y$ is the increasing list of all
alternatives in $Y$ having a fixed spin.

For a linear order $\pi$ on a coloured block $A$, let $H(\pi)$, the
\emph{head} of $\pi$, be the longest prefix of $\pi$ that equals an
initial segment of a colour chain of $A$, and let $T(\pi)$, the
\emph{tail} of $\pi$, be the longest suffix of $\pi$ that equals a
terminal segment of a colour chain of $A$. A nonempty prefix or suffix
of this type determines its colour, so $H(\pi)$ and $T(\pi)$ are well
defined. Write $h(\pi)=|H(\pi)|$ and $t(\pi)=|T(\pi)|$; either length
may be zero. If $A$ contains both spins, then $H(\pi)$ and $T(\pi)$ are
disjoint, since if they have the same spin then every alternative of
the opposite spin lies strictly between them.

Given adjacent coloured blocks $A<B$, we refer to the alternatives of
$A$ and of $B$ as \emph{lower} and \emph{upper}, respectively, and call
a linear order on $A\cup B$ restricting to $\alpha\in\Lin(A)$ and
$\beta\in\Lin(B)$ and satisfying the crossing conditions~\eqref{eq:rules}
a \emph{merge} of $\alpha$ and $\beta$.

\begin{lemma}[Boundary shuffle rule]\label{lem:shuffle}
Fix linear orders $\alpha\in\Lin(A)$ and $\beta\in\Lin(B)$ on adjacent
coloured blocks $A<B$, and write $\alpha=PU$ and $\beta=VS$, where
$U=T(\alpha)$ and $V=H(\beta)$. The merges of $\alpha$ and $\beta$ are
precisely
\begin{equation}\label{eq:shuffle}
 PWS,\qquad W\in U\sh V,
\end{equation}
and their number is $\binom{t(\alpha)+h(\beta)}{t(\alpha)}$.
\end{lemma}
\begin{proof}
Let $\gamma\in\alpha\sh\beta$ satisfy~\eqref{eq:rules} on all crossing
triples, and suppose $\gamma\ne\alpha\beta$. Let $c\in B$ be the first
upper alternative in $\gamma$, and let $U'$ be the list of lower
alternatives appearing after $c$, a suffix of $\alpha$. Two members of
$U'$ of different spins would violate $3N1$ on their triple with $c$. An
inversion $b$ before $a$ ($a<b$) in $U'$ would place $a$ last after $c$
and $b$, violating $1N3$. Finally, if some $y\in A$ of the same spin as $U'$
and larger than some $x\in U'$ preceded $c$, the triple $\{x,y,c\}$
would appear as $ycx$, again violating $1N3$. Hence $U'$ is an
increasing terminal segment of its colour chain, so it is a suffix of
$U$, and every alternative of $P$ precedes all of $B$. By the symmetric
argument, the upper alternatives preceding the last lower alternative
form a prefix of $V$, so every alternative of $S$ follows all of $A$.
Thus $\gamma$ has the form~\eqref{eq:shuffle}, as does
$\alpha\beta=P(UV)S$.

Conversely, let $\gamma=PWS$ with $W\in U\sh V$. For a same-spin lower
pair $a<b$ in $A$, either $a\in P$ precedes all of $B$, or $a\in U$, in
which case $b\in U$ and $a$ precedes $b$; in both cases $1N3$ holds. For
a different-spin lower pair, at least one member lies in $P$ because $U$
is monochromatic, and it precedes every alternative of $B$, so $3N1$
holds. The two cases of an upper pair are symmetric. Distinct shuffles
$W$ give distinct orders $PWS$, which yields the count.
\end{proof}

\begin{corollary}[Merge-tree description]\label{cor:merge-tree}
A linear order $\gamma\in\Lin([n])$ belongs to $\D(T,\sigma)$ if and
only if, at every internal node of $T$ with child leaf sets $A<B$, the restriction $\gamma|_{A\cup B}$ satisfies both of the following.
\begin{enumerate}
\item[(a)] The alternatives of $A$ that follow the first alternative of
$B$ form, in the order in which they appear, a terminal segment of a
colour chain of $A$.
\item[(b)] The alternatives of $B$ that precede the last alternative of
$A$ form, in the order in which they appear, an initial segment of a
colour chain of $B$.
\end{enumerate}
Either list may be empty.
\end{corollary}
\begin{proof}
Every triple receives its condition at the lowest common ancestor of
its leaves, so $\gamma\in\D(T,\sigma)$ if and only if, at every internal
node, $\gamma|_{A\cup B}$ satisfies the crossing
conditions~\eqref{eq:rules}. Fix such a node, put $\alpha=\gamma|_A$ and
$\beta=\gamma|_B$, and write $\alpha=PT(\alpha)$ and $\beta=H(\beta)S$.
By Lemma~\ref{lem:shuffle}, the crossing conditions hold if and only if
$\gamma|_{A\cup B}=PWS$ with $W\in T(\alpha)\sh H(\beta)$. In that case
the list in~(a) is a suffix of $T(\alpha)$ and the list in~(b) is a
prefix of $H(\beta)$, so (a) and~(b) hold. Conversely, the list in~(a)
is always a suffix of $\alpha$; if it is a terminal segment of a colour
chain, it is a suffix of $T(\alpha)$. Likewise the list in~(b) is then a
prefix of $H(\beta)$, and $\gamma|_{A\cup B}$ has the form $PWS$.
\end{proof}

\begin{remark}
Corollary~\ref{cor:merge-tree} presents $\D(T,\sigma)$ as the set of possible outputs of a nondeterministic merge sort along $T$, in which each merge keeps both inputs intact except that it may interleave the tail run of the left input with the head run of the right input.
Each leaf emits its own label, and an internal node that receives $\alpha=PT(\alpha)$ from its
left child and $\beta=H(\beta)S$ from its right child outputs $PWS$,
where $W$ is an arbitrary interleaving of the two increasing runs
$T(\alpha)$ and $H(\beta)$. Equivalently, since every inverted pair of
$\gamma$ has a unique lowest common ancestor, the inversion set of
$\gamma$ splits over the internal nodes, and the inversions at a node
form a Ferrers diagram inside a $t(\alpha)\times h(\beta)$ box. The
boxes at different nodes are not independent, because $t(\alpha)$ and
$h(\beta)$ depend on the choices made below; the matrices $Q_n$ of
Section~\ref{sec:pure-asymptotic} record exactly this dependence for
the balanced alternating tree.
\end{remark}

When all leaves of $A\cup B$ carry the same spin and $D_A$, $D_B$ each
contain the increasing order on their own block, as spin domains
do, the merges of Lemma~\ref{lem:shuffle} are precisely those of the
extended concatenation--shuffle product of Karpov and
Slinko~\cite[Section~4]{KS23} with the increasing orders as designated
orders. Karpov and Slinko~\cite[Theorem~6]{KS23} proved that this
product preserves inclusion-maximality for ample maximal inputs;
Theorem~\ref{thm:maximal} below establishes inclusion-maximality of
$\D(T,\sigma)$ for arbitrary trees and spin assignments.

\begin{lemma}[Colour-chain core]\label{lem:chains}
For every ordered full binary tree $T$ and every binary spin assignment
$\sigma$, every linear order on $[n]$ whose restriction to each spin
class is increasing belongs to $\D(T,\sigma)$.
\end{lemma}
\begin{proof}
Let $\pi\in\Lin([n])$ be increasing within each spin class, and let
$a<b<c$ be a triple whose lowest common ancestor splits into child sets
$A<B$, with $a,b\in A$. If $a$ and $b$ have equal spins, then $a$
precedes $b$ in $\pi$ and $1N3$ holds. Otherwise $c$ shares its spin
with one of $a$ or $b$ and follows that element in $\pi$, so $3N1$
holds. The case $b,c\in B$ is symmetric.
\end{proof}

\begin{lemma}[Crossing witnesses]\label{lem:witness}
At an internal node with child sets $A<B$, let $U\subseteq A$ be a
nonempty terminal segment of one colour chain in $A$, and let
$V\subseteq B$ be a nonempty initial segment of one colour chain in $B$.
Then every linear order on $A\cup B$ of the form
\begin{equation}\label{eq:witness}
 (A\setminus U)^{\uparrow}\,W\,(B\setminus V)^{\uparrow},
 \qquad W\in U^{\uparrow}\sh V^{\uparrow},
\end{equation}
satisfies all triple conditions at this node and below it.
\end{lemma}
\begin{proof}
The orders $\alpha=(A\setminus U)^{\uparrow}U^{\uparrow}$ and
$\beta=V^{\uparrow}(B\setminus V)^{\uparrow}$ are increasing within each
spin class of $A$ and of $B$, respectively, so by
Lemma~\ref{lem:chains} they satisfy all conditions within $A$ and within
$B$. Moreover, $U^{\uparrow}$ is a suffix of $T(\alpha)$ and
$V^{\uparrow}$ is a prefix of $H(\beta)$, so every order of the
form~\eqref{eq:witness} is one of the merges of $\alpha$ and $\beta$
permitted by Lemma~\ref{lem:shuffle}.
\end{proof}

\subsection{Maximality for arbitrary trees and spins}\label{sec:maximal}
\begin{theorem}\label{thm:maximal}
For every ordered full binary tree $T$ on $n\ge1$ leaves and every
binary leaf-spin assignment $\sigma\colon[n]\to\{0,1\}$, the spin
domain $\D(T,\sigma)$ is a unitary, inclusion-maximal coherent Condorcet
domain. Moreover, it is ample for $n\ge2$ and copious for $n\ge3$.
\end{theorem}
\begin{proof}
We have seen that $\D(T,\sigma)$ is a unitary coherent Condorcet domain.
We prove ampleness (for $n\ge2$) and copiousness (for $n\ge3$) by
induction on~$n$; for $n\le2$ we have $\D(T,\sigma)=\Lin([n])$.

Suppose that $n\ge3$ and let $A<B$ be the child leaf sets of the root of
$T$. For a pair or triple contained in $A$ or in $B$, the desired
restrictions follow from the inductive hypothesis and forward
concatenation with the increasing order on the other child.

For a crossing pair $a\in A$ and $c\in B$, the increasing order places
$a$ before $c$. Taking $U=\{x\in A:\sigma(x)=\sigma(a),\,x\ge a\}$,
$V=\{y\in B:\sigma(y)=\sigma(c),\,y\le c\}$, and
$W=V^{\uparrow}U^{\uparrow}$ in Lemma~\ref{lem:witness} yields an order
in $\D(T,\sigma)$ that places $c$ before $a$. This proves ampleness.

Now let $a<b<c$ be a crossing triple with $a,b\in A$. Ampleness of the
child domain and forward concatenation yield the restrictions $abc$ and
$bac$. By~\eqref{eq:rules}, the two remaining permitted patterns are
$acb$ and $cab$ if $\sigma(a)=\sigma(b)$ (condition $1N3$), and $acb$
and $bca$ if $\sigma(a)\ne\sigma(b)$ (condition $3N1$). We realise them
by Lemma~\ref{lem:witness}, with $V$ as above. If
$\sigma(a)=\sigma(b)$, take $U$ as above, so that $U$ contains $a$ and
$b$: the choice $W=V^{\uparrow}U^{\uparrow}$ gives $cab$, and a shuffle
$W$ placing $c$ between $a$ and $b$ gives $acb$. If
$\sigma(a)\ne\sigma(b)$, let $U$ be the terminal segment of a colour
chain of $A$ starting at $b$ (respectively, at $a$) and let
$W=V^{\uparrow}U^{\uparrow}$; the other member of $\{a,b\}$ lies in
$A\setminus U$ and precedes $c$, giving $acb$ (respectively, $bca$).
The case $b,c\in B$ is symmetric, with the roles of $U$ and $V$
exchanged. Thus every triple realises all four restrictions permitted by
its assigned condition, proving copiousness.

Finally, let $n\ge3$ and $\pi\in\Lin([n])\setminus\D(T,\sigma)$. Then
$\pi$ violates the assigned never condition on some triple $\{a,b,c\}$,
so by copiousness $\D(T,\sigma)\cup\{\pi\}$ has at least five distinct
restrictions to $\{a,b,c\}$. The six linear orders on $\{a,b,c\}$
partition into the two three-voter cyclic profiles
\[
 \{abc,bca,cab\}\qquad\text{and}\qquad\{acb,cba,bac\},
\]
so any five of them contain a complete cyclic profile, and three orders
of $\D(T,\sigma)\cup\{\pi\}$ realising it have a majority cycle on
$\{a,b,c\}$. Hence $\D(T,\sigma)$ is inclusion-maximal.
\end{proof}

\section{The balanced alternating family}\label{sec:alternating}
For each dyadic integer $n=2^k$ ($k\ge1$), let $D_n$ denote the spin
domain on the binary tree with all $n$ leaves at depth $k$
and alternating spins $\sigma(2i-1)=0$, $\sigma(2i)=1$. We call this
the balanced alternating domain and set $d_n=|D_n|$. Thus
$D_2=\{12,21\}$ and $D_{2n}=\JoinOp(D_n,D_n)$ (with labels shifted by
$n$ on the right copy); for example,
\begin{equation}\label{eq:D4}
 D_4=\{1234,1243,1324,1423,2134,2143,2314,2413\}.
\end{equation}

Here \emph{alternating} refers to the leaf spins. For dyadic $n\ge8$,
the defining conditions of $D_n$ on the standard axis differ from the
coherent set-alternating scheme of~\cite[Definition~2]{KMRZ25}, in which
the never condition on a triple
$a<b<c$ depends solely on membership of the middle alternative $b$ in a
fixed subset of $[n]$: in $D_8$ the triples $(1,3,5)$ and $(2,3,5)$
share their middle alternative, yet the paired spins are equal in
$(1,3,5)$ and opposite in $(2,3,5)$, yielding conditions $1N3$ and
$3N1$, respectively. The same triples have these conditions in every
larger balanced alternating domain.

For every dyadic $n\ge2$, the
\emph{reverse-complement} map, which reverses a linear order and replaces
each label $i$ by $n+1-i$, is an involution of $D_n$. Indeed, label
reflection exchanges the left and right child subtrees at every internal
node of the balanced tree and, because $n$ is even, complements all leaf
spins (preserving whether two paired spins are equal or opposite), so it
interchanges the two rows of~\eqref{eq:rules}, while simultaneously
reversing every linear order and reflecting labels
interchanges the never conditions $1N3$ and $3N1$.

Forward concatenation gives $d_{2n}\ge d_n^2$, so the sequence
$d_{2^k}^{1/2^k}$ is nondecreasing. It is also bounded: every order in a
coherent domain avoids the pattern $321$ relative to the witnessing
axis, since a decreasing triple $cba$ ($a<b<c$) violates both $1N3$ and
$3N1$, so the classical enumeration of $321$-avoiding permutations by
the Catalan numbers (see Knuth~\cite[p.~64]{Knuth73}) gives
$d_n\le\frac{1}{n+1}\binom{2n}{n}<4^n$, as noted
in~\cite[Proposition~2]{KMRZ25}. Hence the limiting exponential growth
rate
\begin{equation}\label{eq:Lambda}
 \Lambda:=\lim_{k\to\infty}d_{2^k}^{1/2^k}\le 4
\end{equation}
exists.

Let $O_n=(1,3,\ldots,n-1)$ and $V_n=(2,4,\ldots,n)$ denote the odd and
even colour chains of $[n]$. By Lemma~\ref{lem:chains}, the two
\emph{colour-block orders} $O_nV_n$ and $V_nO_n$ belong to $D_n$; they
are the orders with the longest heads and tails.

\begin{proposition}[Boundary lengths]\label{prop:boundary}
Let $n=2m\ge4$ be a dyadic integer.
\begin{enumerate}
\item[(i)] Every order in $D_n$ starts with $1$ or $2$ and ends with
$n-1$ or $n$; in particular, $h(\pi)\ge1$ and $t(\pi)\ge1$ for every
$\pi\in D_n$.
\item[(ii)] If $\pi\in D_n$ satisfies $h(\pi)=m$ or $t(\pi)=m$, then
$\pi\in\{O_nV_n,V_nO_n\}$.
\end{enumerate}
\end{proposition}
\begin{proof}
(i) The leaves $1$ and $2$ are siblings of opposite spins, so every
triple $\{1,2,c\}$ with $c\ge3$ receives condition $3N1$ and no
alternative $c\ge3$ can rank first. The statement about the last
alternative follows by reverse-complement symmetry.

(ii) Suppose that $\pi\in D_n$ starts with one entire colour chain, and
that the remaining colour chain has an inversion, with $b$ preceding $a$
and $a<b$. Let $b'$ be the sibling leaf of $b$. It has the opposite spin
to $b$, so it lies in the initial colour chain of $\pi$, and
$a<\min(b,b')$ because $a$ and $b$ have the same parity. At the lowest
common ancestor of $\{a,b,b'\}$, the paired leaves $b,b'$ lie in the
right child with opposite spins, so the triple receives condition $1N3$;
yet both $b'$ and $b$ precede $a$ in $\pi$, a contradiction. Hence
$h(\pi)=m$ forces $\pi\in\{O_nV_n,V_nO_n\}$, and the case $t(\pi)=m$
follows by reverse-complement symmetry.
\end{proof}

\begin{remark}
Recall that a Condorcet domain has \emph{maximal width} if it contains a linear order together with its reverse. Danilov, Karzanov, and Koshevoy~\cite{DKK12} proved that the inclusion-maximal peak-pit domains of maximal width are precisely the tiling domains represented by rhombus tilings (see also Puppe and Slinko~\cite[Theorem~3.5]{PS24}). By Proposition~\ref{prop:boundary}(i), for every dyadic $n\ge4$ no order of $D_n$ has its reverse in $D_n$. Hence $D_n$ is an inclusion-maximal coherent (and peak-pit) domain without maximal width.

By~\cite{GL25}, every inclusion-maximal peak-pit Condorcet domain is
directly connected, so every spin domain $\D(T,\sigma)$
(and in particular $D_n$) is directly connected: every pair of orders is
joined within the domain by a shortest path in the permutohedron, the
graph on $\Lin([n])$ in which two linear orders are adjacent if they
differ by a transposition of adjacent alternatives.
\end{remark}

\section{The asymptotic size of the alternating domain}\label{sec:pure-asymptotic}
We now determine the sharp asymptotic behaviour of $d_n=|D_n|$ for the
balanced alternating family.
Throughout this section, $n$ runs over powers of two starting at $n=2$,
and we set $m=n/2$. Our main analytic result refines the root
limit~\eqref{eq:Lambda} to an asymptotic equivalent by controlling the
doubling multipliers $d_{2n}/d_n^2$.

\begin{theorem}\label{thm:pure-asymptotic}
There exists a constant $A>0$ such that $d_n\sim A\Lambda^n$ along
dyadic $n=2^k\to\infty$. Moreover, $\Lambda$ and $A$ satisfy the
certified inequalities
\begin{equation}\label{eq:certified-asymptotic}
\begin{aligned}
 2.2348803163620268&<\Lambda<2.2348803163620273,\\
 0.23761446759846&<A<0.23761446759848.
\end{aligned}
\end{equation}
\end{theorem}

\subsection{An exact recurrence for both ends of an order}\label{sec:recurrence}
For $n=2^k\ge2$ and $m=n/2$, define a matrix $Q_n$ indexed by
nonnegative integers $i,j\ge0$ by setting
\[
 Q_n(i,j):=\#\{\pi\in D_n : h(\pi)\ge i \text{ and } t(\pi)\ge j\}
 \qquad(0\le i,j\le m),
\]
and extending $Q_n$ by zeros whenever $\max(i,j)>m$. Equivalently,
$Q_n(i,j)$ counts orders in $D_n$ whose first $i$ entries are the $i$
smallest alternatives of some colour in increasing order and whose last
$j$ entries are the $j$ largest alternatives of some colour in
increasing order; an index of zero imposes no condition on that end, and
each positive-length event determines its own colour. In particular,
$Q_n(0,0)=d_n$. By the reverse-complement symmetry of $D_n$, each matrix
$Q_n$ is symmetric. At $n=2$ ($m=1$), both orders $12,21\in D_2$ have
$h=t=1$, so $Q_2$ is the $2\times2$ matrix with all four entries equal
to~$2$ (extended by zeros).

Define a symmetric infinite kernel $T$ on nonnegative integer indices by
\[
 T_{00}=1,\qquad T_{0j}=T_{i0}=0\ \ (i,j\ge1),\qquad
 T_{st}=\binom{s+t-2}{s-1}\ \ (s,t\ge1).
\]

\begin{proposition}[Boundary-length doubling recurrence]\label{prop:recurrence}
For every dyadic integer $n=2m\ge2$,
\begin{equation}\label{eq:Qstep}
 Q_{2n}=Q_n T Q_n + R_n,
\end{equation}
where the symmetric correction matrix $R_n$ vanishes on
$0\le i,j\le m$ and on $\max(i,j)>2m$, and its remaining entries are
given (up to symmetry) by
\begin{align}
 R_n(m+p,j)&=\sum_{t=p}^m\binom{m+t-p-1}{m-1}Q_n(t,j)
 &&(1\le p\le m,\ 0\le j\le m),\label{eq:Qside}\\
 R_n(m+p,m+q)&=2\binom{2m-p-q}{m-p}
 &&(1\le p,q\le m).\label{eq:Qcorner}
\end{align}
\end{proposition}
\begin{proof}
Since $Q_n$ is supported on $\{0,\ldots,m\}^2$, the product $Q_nTQ_n$ is
likewise supported on $\{0,\ldots,m\}^2$. We therefore evaluate
$Q_{2n}(i,j)$ separately for the three index regions: $0\le i,j\le m$,
the side strip $i=m+p$ ($1\le p\le m$) with $0\le j\le m$ (the
transposed strip follows by symmetry), and the corner $i=m+p$, $j=m+q$
($1\le p,q\le m$).

Every order $\gamma\in D_{2n}=\JoinOp(D_n,D_n)$ arises uniquely as a
permitted merge of a lower-block order $\alpha\in D_n$ on $A=[n]$ and an
upper-block order $\beta\in D_n$ on $B=\{n+1,\ldots,2n\}$. If
$\gamma=\alpha\beta$ is a forward concatenation, then for $i,j\le m$ the
first $i$ entries of $\gamma$ agree with those of $\alpha$ and the last
$j$ entries agree with those of $\beta$, contributing
$Q_n(i,0)T_{00}Q_n(0,j)$.

In every non-concatenation merge, let $x\in B$ be the first upper
alternative and $y\in A$ be the last lower alternative in $\gamma$, so
that $x$ precedes $y$. Write $\gamma=P'W'S'$, where $W'$ is the
contiguous factor from $x$ to $y$ inclusive, containing $s\ge1$ lower
alternatives (forming a suffix $U'$ of $\alpha$) and $t\ge1$ upper
alternatives (forming a prefix $V'$ of $\beta$). By
Lemma~\ref{lem:shuffle}, $U'$ is a suffix of $T(\alpha)$ and $V'$ is a prefix of
$H(\beta)$. Thus $U'$ consists of the $s$ largest alternatives
of one colour in $A$ in increasing order (so $t(\alpha)\ge s$ and
$1\le s\le m$), $V'$ consists of the $t$ smallest alternatives of one
colour in $B$ in increasing order (so $h(\beta)\ge t$ and
$1\le t\le m$), and conversely every shuffle $W'\in U'\sh V'$ starting
with the first element of $V'$ and ending with the last element of $U'$
produces a valid order $\gamma\in D_{2n}$ from which $\alpha,\beta,s,t$,
and $W'$ are uniquely recovered. Fixing the first and last entries of
$W'$ leaves $s-1$ lower and $t-1$ upper alternatives to interleave
freely, giving $\binom{s+t-2}{s-1}=T_{st}$ possibilities.

When $0\le i,j\le m$, we have $|P'|=n-s=2m-s\ge m\ge i$ and
$|S'|=n-t=2m-t\ge m\ge j$. The prescribed initial $i$ and final $j$
entries of $\gamma$ therefore lie entirely inside $P'$ and $S'$,
respectively, and hence match the corresponding end conditions on
$\alpha$ and $\beta$. Summing over $s,t\in\{1,\ldots,m\}$ and adding the
concatenation term gives $Q_{2n}(i,j)=(Q_nTQ_n)_{ij}$ for
$0\le i,j\le m$.

Now suppose $i=m+p$ ($1\le p\le m$) and $0\le j\le m$. For $\gamma$ to
start with the $m+p$ smallest alternatives of some colour $c\in\{0,1\}$
in $[2n]$, its first $m$ entries must exhaust the colour-$c$ chain of
$A$, followed immediately by the $p$ smallest colour-$c$ alternatives of
$B$. In particular, the first upper alternative $x$ appears at position
$m+1$, so all $m$ remaining lower alternatives (those of the opposite
colour $\bar c$ in $A$) lie after $x$, giving $s=m$. By
Proposition~\ref{prop:boundary}(ii) (and trivially for $n=2$),
having an entire colour chain of $A$ as a prefix forces $\alpha$ to be
the colour-block order of $D_n$ starting with colour~$c$. Moreover, the
colour $c$ is uniquely determined by the first alternative of $\beta$
(since $p\ge1$). Thus $\alpha$ is uniquely forced by $\beta$, the
interleaving window $W'$ involves all $m$ lower labels of colour $\bar c$
together with $t$ upper labels of colour $c$ (where $p\le t\le m$ and
$h(\beta)\ge t$), begins with the first $p$ upper labels, and ends with
a lower label. Because $|S'|=n-t\ge m\ge j$, the trailing condition on
$\gamma$ reduces to $t(\beta)\ge j$, so the valid choices of $\beta$ are
counted precisely by $Q_n(t,j)$. For each such $\beta$, the first $p$
positions and the last position of $W'$ are prescribed, leaving $m-1$
lower and $t-p$ upper labels to interleave in
$\binom{m+t-p-1}{m-1}$ ways. Summing over $p\le t\le m$ proves~\eqref{eq:Qside}.

Finally, suppose $i=m+p$ and $j=m+q$ with $1\le p,q\le m$. Because
$(m+p)+(m+q)\le 4m=2n$, the prescribed initial segment of length $m+p$
and final segment of length $m+q$ occupy disjoint positions in $\gamma$.
Since $[2n]$ contains only $n=2m<2m+p+q$ alternatives of each colour,
the two segments must have opposite colours. By the preceding case and
its reverse-complement dual, each of the two choices for the initial
colour $c\in\{0,1\}$ uniquely forces both $\alpha$ and $\beta$ to be the
colour-block orders starting with colour~$c$ and ending with
colour~$\bar c$. By Lemma~\ref{lem:shuffle}, the middle factor $W$
freely shuffles the $m$ lower labels of colour $\bar c$ with the $m$
upper labels of colour $c$, subject only to beginning with the first $p$
upper labels and ending with the last $q$ lower labels. Removing those
fixed $p$ initial and $q$ final entries leaves $m-p$ upper and $m-q$
lower labels to interleave in $\binom{2m-p-q}{m-p}$ ways. Multiplying by
the two choices of initial colour yields~\eqref{eq:Qcorner}.
\end{proof}

\subsection{Control of the doubling multipliers}\label{sec:multipliers}
Normalise $Q_n$ by setting $P_n:=Q_n/d_n$, let
$e_0=(1,0,0,\ldots)^{\mathsf T}$, and define the marginal boundary-length
vector $u_n:=P_ne_0$. Thus $u_n(i)$ is the probability that a uniformly
random order in $D_n$ satisfies $h(\pi)\ge i$; by symmetry of $P_n$, it
is also the probability that $t(\pi)\ge i$, and $e_0^{\mathsf T}P_n=u_n^{\mathsf T}$.
Define the covariance defect $C_n$, the doubling multiplier $\mu_n$, and
the normalised correction $L_n$ by
\[
 C_n:=P_n-u_nu_n^{\mathsf T},\qquad
 \mu_n:=\frac{d_{2n}}{d_n^2}=u_n^{\mathsf T}Tu_n,\qquad
 L_n:=\frac{R_n}{d_{2n}}.
\]
Here the formula $\mu_n=u_n^{\mathsf T}Tu_n$ follows directly from the
$(0,0)$ entry of~\eqref{eq:Qstep} since $R_n(0,0)=0$. Since
$u_n(0)=u_n(1)=1$ (as every order in $D_n$ starts with $1$ or $2$),
the nonnegative terms $T_{00}=1$ and $T_{11}=1$ give the uniform lower
bound $\mu_n\ge2$. Our aim is to show that $u_n$ converges in a weighted
$\ell^1$ norm with respect to which the quadratic form
$u\mapsto u^{\mathsf T}Tu$ is continuous. Up to the correction $L_n$,
the recurrence~\eqref{eq:Qstep} is the squaring step
$P_{2n}=P_nTP_n/\mu_n$, under which the covariance defect is squared;
Lemma~\ref{lem:contraction} gives explicit bounds for this step.

Fix the weight $z:=201/100$. For vectors $x=(x_i)_{i\ge0}$ and matrices
$X=(X_{ij})_{i,j\ge0}$, define the weighted $\ell^1$ norms
\[
 \|x\|_z:=\sum_{i\ge0}z^i|x_i|,\qquad
 \|X\|_z:=\sum_{i,j\ge0}z^{i+j}|X_{ij}|.
\]
Since $T_{00}=1$, $T_{0j}=T_{i0}=0$ for $i,j\ge1$, and
$T_{st}=\binom{s+t-2}{s-1}\le 2^{s+t-2}<z^{s+t}$ for $s,t\ge1$, we have
$0\le T_{ij}\le z^{i+j}$ for all $i,j\ge0$. Consequently,
\begin{equation}\label{eq:kernel-bounds}
 \|XTY\|_z\le\|X\|_z\|Y\|_z,\qquad
 \|XTy\|_z\le\|X\|_z\|y\|_z,\qquad
 |x^{\mathsf T}Ty|\le\|x\|_z\|y\|_z,
\end{equation}
and $\|xy^{\mathsf T}\|_z=\|x\|_z\|y\|_z$. Put
\[
 H_n:=\|u_n\|_z,\qquad
 \delta_n:=\|C_n\|_z,\qquad
 \varepsilon_n:=\|L_n\|_z,
\]
so that $\|P_n\|_z=\|u_nu_n^{\mathsf T}+C_n\|_z\le H_n^2+\delta_n$.

\begin{lemma}[Correction and contraction bounds]\label{lem:contraction}
Let $z=201/100$ and $\ell=11/5$.
\begin{enumerate}
\item[(a)] If $n\ge2$ is dyadic, $d_n>\ell^n$, and $\|P_n\|_z<65$, then
\begin{equation}\label{eq:prefactor-epsilon}
 \varepsilon_n\le
 130\left(\frac{z^2}{(z-1)\ell^2}\right)^{n/2}
 +402\left(\frac{z}{\ell}\right)^{2n}.
\end{equation}
\item[(b)] For every dyadic $n\ge2$, suppressing the subscript $n$ and
writing primes for size $2n$,
\begin{equation}\label{eq:general-contract}
 \|u'-u\|_z\le\frac{H}{2}\delta+\varepsilon,\qquad
 \delta'\le\left(\frac12+\frac{H^2}{4}\right)\delta^2
 +(1+2H+H\delta+\varepsilon)\varepsilon.
\end{equation}
In particular, whenever $H\le8$ and $8\delta+\varepsilon\le1$,
\begin{equation}\label{eq:prefactor-contract}
 \|u'-u\|_z\le4\delta+\varepsilon,\qquad
 \delta'\le17\delta^2+18\varepsilon.
\end{equation}
\end{enumerate}
\end{lemma}
\begin{proof}
For part~(a), let $m=n/2$. In~\eqref{eq:Qside}, fix $t\in\{1,\ldots,m\}$
and sum the coefficient $\binom{m+t-p-1}{m-1}$ weighted by $z^{m+p}$
over $1\le p\le t$. Setting $a=t-p$ and extending the sum to all
$a\ge0$ gives
\[
\begin{aligned}
 \sum_{p=1}^t\binom{m+t-p-1}{m-1}z^{m+p}
 &\le z^{m+t}\sum_{a\ge0}\binom{m+a-1}{m-1}z^{-a}\\
 &=z^{m+t}(1-z^{-1})^{-m}
 =z^t\left(\frac{z^2}{z-1}\right)^m.
\end{aligned}
\]
Multiplying by $Q_n(t,j)z^j$ and summing over $t,j$ bounds the weighted
norm of the side strip~\eqref{eq:Qside} by
$\|Q_n\|_z[z^2/(z-1)]^m=d_n\|P_n\|_z[z^2/(z-1)]^m$. By symmetry, the two
side strips together contribute at most
$2d_n\|P_n\|_z[z^2/(z-1)]^m$ to $\|R_n\|_z$. For the corner
block~\eqref{eq:Qcorner}, put $a=m-p$ and $b=m-q$, so that
$(m+p)+(m+q)=4m-a-b=2n-a-b$. Using
\[
 \sum_{a,b\ge0}\binom{a+b}{a}z^{-a-b}
 =\sum_{k\ge0}(2/z)^k
 =\frac{1}{1-2/z}=201,
\]
we bound the weighted norm of the corner block by
$2\cdot 201\,z^{2n}=402z^{2n}$. Dividing $\|R_n\|_z$ by $d_{2n}$ and
using $d_{2n}\ge d_n^2$, $d_n>\ell^n$ (so $d_n/d_{2n}\le 1/d_n<\ell^{-n}$
and $1/d_{2n}\le 1/d_n^2<\ell^{-2n}$), and $\|P_n\|_z<65$
gives~\eqref{eq:prefactor-epsilon}.

For part~(b), dividing~\eqref{eq:Qstep} by $d_{2n}=\mu d_n^2$ gives
$P'=PTP/\mu+L$. Set $a:=CTu/\mu$ and $e:=Le_0$. Since
$Ce_0=P e_0-u(u^{\mathsf T}e_0)=u-u=0$ and $C,T$ are symmetric, we also
have $e_0^{\mathsf T}C=0$ and $a^{\mathsf T}e_0=u^{\mathsf T}TCe_0/\mu=0$.
Substituting $P=uu^{\mathsf T}+C$ and $\mu=u^{\mathsf T}Tu$ into
$P'=PTP/\mu+L$ expands to
\[
 P'=uu^{\mathsf T}+ua^{\mathsf T}+au^{\mathsf T}+\frac{CTC}{\mu}+L.
\]
Multiplying on the right by $e_0$ yields $u'=u+a+e$, and subtracting
$u'(u')^{\mathsf T}=(u+a+e)(u+a+e)^{\mathsf T}$ yields
\[
 C'=\frac{CTC}{\mu}-aa^{\mathsf T}+L
 -(u+a)e^{\mathsf T}-e(u+a)^{\mathsf T}-ee^{\mathsf T}.
\]
By~\eqref{eq:kernel-bounds} and $\mu\ge2$, we have
$\|a\|_z=\|CTu\|_z/\mu\le H\delta/2$ and
$\|e\|_z=\|Le_0\|_z\le\|L\|_z=\varepsilon$. Applying the triangle
inequality together with~\eqref{eq:kernel-bounds} and
$\|xy^{\mathsf T}\|_z=\|x\|_z\|y\|_z$ gives
\[
 \|u'-u\|_z\le\|a\|_z+\|e\|_z\le\frac{H}{2}\delta+\varepsilon
\]
and
\[
 \delta'\le\frac{\delta^2}{2}+\frac{H^2\delta^2}{4}+\varepsilon
 +2\left(H+\frac{H\delta}{2}\right)\varepsilon+\varepsilon^2
 =\left(\frac12+\frac{H^2}{4}\right)\delta^2
 +(1+2H+H\delta+\varepsilon)\varepsilon,
\]
proving~\eqref{eq:general-contract}. When $H\le8$ and
$8\delta+\varepsilon\le1$, we have $H/2\le4$, $1/2+H^2/4\le 33/2<17$,
and $1+2H+H\delta+\varepsilon\le 17+(8\delta+\varepsilon)\le18$, which
yields~\eqref{eq:prefactor-contract}.
\end{proof}

\subsection{Initial estimates and proof of Theorem~\ref{thm:pure-asymptotic}}\label{sec:proof-asymptotic}
\begin{proof}[Proof of Theorem~\ref{thm:pure-asymptotic}]
Starting from $Q_2$, integer evaluation of the
recurrence~\eqref{eq:Qstep}--\eqref{eq:Qcorner} through $Q_{512}$,
followed by exact rational evaluation of the defining weighted sums,
gives the starting estimates at $n=256$:
\begin{equation}\label{eq:finite-cert}
 H_{256}<7.006,\qquad
 \delta_{256}<6\cdot10^{-9},\qquad
 \varepsilon_{256}<4\cdot10^{-21},\qquad
 d_{256}>(11/5)^{256}.
\end{equation}
Since $H_{256}\le8$ and $8\delta_{256}+\varepsilon_{256}<1$,
Lemma~\ref{lem:contraction}(b) applies at $n=256$ and yields
\[
 H_{512}\le H_{256}+4\delta_{256}+\varepsilon_{256}<7.01,\qquad
 \delta_{512}\le 17\delta_{256}^2+18\varepsilon_{256}<10^{-15}.
\]
Furthermore, $d_{256}>\ell^{256}$ (with $\ell=11/5$) and $d_{2n}\ge d_n^2$
imply inductively that $d_n>\ell^n$ for all dyadic $n\ge256$.

Set $n_j:=512\cdot2^j$ for $j\ge0$, $D:=10^{-15}$, and $b:=10^{-19}$.
Define
\[
 B_1:=\left(\frac{z^2}{(z-1)\ell^2}\right)^{256},\qquad
 B_2:=\left(\frac{z}{\ell}\right)^{1024}.
\]
Substituting $z=201/100$ and $\ell=11/5$ gives
$130B_1+402B_2<b$ and $\max(B_1,B_2)<1/2$. For any $0<\theta\le1/2$ and
integer $j\ge0$, repeated squaring gives $\theta^{2^j}\le 2^{-j}\theta$
(by induction on $j$, since $(2^{-j}\theta)^2\le 2^{-j}\cdot\frac12\theta$).
Hence, by Lemma~\ref{lem:contraction}(a), whenever $\|P_{n_j}\|_z<65$ we
obtain
\[
 \varepsilon_{n_j}\le 130B_1^{2^j}+402B_2^{2^j}
 \le 2^{-j}(130B_1+402B_2)\le b2^{-j}.
\]

We now prove by induction on $j\ge0$ that
\[
 \delta_{n_j}\le D2^{-j}\qquad\text{and}\qquad
 H_{n_j}\le H_{512}+\sum_{i=0}^{j-1}(4D+b)2^{-i}.
\]
The base case $j=0$ holds because $\delta_{512}<D$. Assuming the bounds
at index $j$, note that $H_{n_j}<7.01+2(4D+b)<8$, whence
$\|P_{n_j}\|_z\le H_{n_j}^2+\delta_{n_j}<64+D<65$. Therefore
$\varepsilon_{n_j}\le b2^{-j}$, and $8\delta_{n_j}+\varepsilon_{n_j}<1$,
so~\eqref{eq:prefactor-contract} applies at $n_j$. Since $17D<1/4$ and
$18b<D/4$, we obtain
\[
 \delta_{n_{j+1}}\le 17\delta_{n_j}^2+18\varepsilon_{n_j}
 \le\frac14\delta_{n_j}+18b2^{-j}
 \le\left(\frac14+\frac14\right)D2^{-j}=D2^{-(j+1)},
\]
while $\|u_{n_{j+1}}-u_{n_j}\|_z\le 4\delta_{n_j}+\varepsilon_{n_j}\le(4D+b)2^{-j}$
gives
\[
 H_{n_{j+1}}\le H_{n_j}+\|u_{n_{j+1}}-u_{n_j}\|_z
 \le H_{512}+\sum_{i=0}^j(4D+b)2^{-i},
\]
completing the induction.

Consequently, the sequence $(u_{n_j})_{j\ge0}$ (each vector extended by
zeros) is Cauchy in the weighted $\ell^1$ Banach space with norm
$\|\cdot\|_z$, and therefore converges to a limit vector $u_\infty$
satisfying $\|u_\infty\|_z\le8$. Setting $S:=8D+2b=8.0002\cdot10^{-15}$,
summing the drift bounds from $j$ onward gives
$\|u_{n_j}-u_\infty\|_z\le S2^{-j}$. Using the symmetry of $T$, the
bilinear estimate~\eqref{eq:kernel-bounds}, and
$\|u_{n_j}+u_\infty\|_z\le\|u_{n_j}\|_z+\|u_\infty\|_z\le16$, we deduce
that
\[
 |\mu_{n_j}-r|
 =|(u_{n_j}-u_\infty)^{\mathsf T}T(u_{n_j}+u_\infty)|
 \le 16S2^{-j},\qquad
 r:=u_\infty^{\mathsf T}Tu_\infty\ge2.
\]

For any dyadic $n\ge2$, telescoping the identity
$\frac{\log d_{2N}}{2N}-\frac{\log d_N}{N}=\frac{1}{2N}\log\mu_N$ over
$N=2^i n$ ($i=0,1,\ldots$) and using $d_{2^k}^{1/2^k}\to\Lambda$ yields
\begin{equation}\label{eq:telescope}
 n\log\Lambda-\log d_n=\sum_{i\ge0}2^{-i-1}\log\mu_{2^in}.
\end{equation}
The weights $2^{-i-1}$ are positive and sum to~$1$, and
$\sup_{i\ge0}|\log\mu_{2^in}-\log r|\to0$ as $n=2^k\to\infty$. Thus
$n\log\Lambda-\log d_n\to\log r$, proving $d_n\sim A\Lambda^n$ with
$A:=1/r>0$.

Finally, to certify the numerical enclosures~\eqref{eq:certified-asymptotic},
put $r_{\pm}:=\mu_{512}\pm16S$. Summing the drift bounds forward from
$n_0=512$ gives $\|u_{n_j}-u_{512}\|_z\le S$ for every $j\ge0$ and hence
also $\|u_\infty-u_{512}\|_z\le S$. The same quadratic-form estimate
shows that $|\mu_{n_j}-\mu_{512}|\le 16S$ for all $j\ge0$ and
$|r-\mu_{512}|\le16S$, so every multiplier $\mu_{512\cdot2^i}$ ($i\ge0$)
and the limit $r$ lie in $[r_-,r_+]$ (with $r_->0$). Substituting this
enclosure into~\eqref{eq:telescope} at $n=512$ yields
\[
 \frac{1}{r_+}\le A\le\frac{1}{r_-},\qquad
 d_{512}r_-\le\Lambda^{512}\le d_{512}r_+.
\]
Write $A_-,A_+$ and $\Lambda_-,\Lambda_+$ for the rational endpoints
displayed in~\eqref{eq:certified-asymptotic}. Substitution of
$\mu_{512}=(Q_{512}e_0)^{\mathsf T}T(Q_{512}e_0)/d_{512}^2$, with
$Q_{512}$ determined by~\eqref{eq:Qstep}--\eqref{eq:Qcorner}, gives
the exact rational inequalities
\[
 A_-r_+<1<A_+r_-,\qquad
 \Lambda_-^{512}<d_{512}r_-,\qquad
 d_{512}r_+<\Lambda_+^{512}.
\]
Together with the preceding bounds on $A$ and $\Lambda^{512}$, these
establish~\eqref{eq:certified-asymptotic}.
\end{proof}

\section{Domains on every number of alternatives}\label{sec:consequences}
\subsection{Joining balanced domains of different sizes}\label{sec:all-integers}
Let $f_{\mathrm{coh}}(N)$ denote the maximum cardinality of a coherent
Condorcet domain on $N$ alternatives~\cite{KMRZ25}, so that
$f_{\mathrm{coh}}(N)\le f(N)$. For a domain $X$ of linear orders on a
coloured block, define the matrix $Q_X$ on nonnegative integer indices
by
\[
 Q_X(i,j):=\#\{\pi\in X : h(\pi)\ge i \text{ and } t(\pi)\ge j\},
\]
so that $Q_X(0,0)=|X|$ and $Q_{D_n}=Q_n$.

\begin{lemma}[Boundary matrices of a join]\label{lem:join}
Let $A<B$ be adjacent coloured blocks, let $X_A\subseteq\Lin(A)$ and
$X_B\subseteq\Lin(B)$, and let $X=\JoinOp(X_A,X_B)$. Then
$|X|=e_0^{\mathsf T}Q_{X_A}TQ_{X_B}e_0$. If, moreover, $A$ and $B$ each
contain both spins, then $Q_X\ge Q_{X_A}TQ_{X_B}$ entrywise.
\end{lemma}
\begin{proof}
By Lemma~\ref{lem:shuffle}, each pair $(\alpha,\beta)\in X_A\times X_B$
has exactly $\binom{t(\alpha)+h(\beta)}{t(\alpha)}$ merges in $X$, and
merges of distinct pairs are distinct. Two applications of the
hockey-stick identity give
\[
 \binom{\tau+\eta}{\tau}=\sum_{s=0}^{\tau}\sum_{t=0}^{\eta}T_{st}
 \qquad(\tau,\eta\ge0),
\]
and summing over all pairs proves the first claim. Now let $A$ and $B$
contain both spins, and let $\gamma=PWS$ be a merge of $\alpha$ and
$\beta$. Since $H(\alpha)$ and $T(\alpha)$ are disjoint, $H(\alpha)$ is
a prefix of $P$ and hence of $\gamma$; because $A<B$, it is an initial
segment of a colour chain of $A\cup B$, so $h(\gamma)\ge h(\alpha)$.
Symmetrically, $t(\gamma)\ge t(\beta)$. Hence all merges of pairs with
$h(\alpha)\ge i$ and $t(\beta)\ge j$ are counted by $Q_X(i,j)$, and the
same summation gives $Q_X(i,j)\ge(Q_{X_A}TQ_{X_B})_{ij}$.
\end{proof}

\begin{theorem}\label{thm:all-integers}
For every integer $N\ge1$ there is an ordered full binary tree $T_N$ on
$N$ leaves such that, for the alternating spin assignment
$\sigma(2i-1)=0$, $\sigma(2i)=1$,
\begin{equation}\label{eq:all-integer-bound}
 |\D(T_N,\sigma)|\ge 0.2029\,\Lambda^N .
\end{equation}
In particular, $f_{\mathrm{coh}}(N)\ge0.2029\,\Lambda^N$ for every
$N\ge1$, and the same bound holds for peak-pit and for unrestricted
Condorcet domains. If $512$ divides $N$, the constant $0.2029$ can be
replaced by $(1-10^{-12})A$.
\end{theorem}
\begin{proof}
Write $N=n_1+\cdots+n_q$ with powers of two $n_1>\cdots>n_q$, and split
$[N]$ into consecutive blocks $B^{(1)}<\cdots<B^{(q)}$ of sizes
$n_1,\ldots,n_q$. Let $T_N$ carry the balanced tree on each block and
join the blocks successively from the left. Every block of size at
least $2$ starts at an odd label, so its subtree domain is a shifted
copy of $D_{n_i}$, and every union $B^{(1)}\cup\cdots\cup B^{(k)}$ with
$n_k\ge2$ contains both spins. Let $Q_1$ denote the $2\times2$ all-ones
matrix extended by zeros, which is the matrix $Q_X$ of a single leaf. Applying the second
part of Lemma~\ref{lem:join} to the joins with blocks of size at least
$2$, and the first part to the final join if $q\ge2$ and $n_q=1$, we obtain, since
$T$ and all $Q_n$ are nonnegative,
\begin{equation}\label{eq:LN}
 |\D(T_N,\sigma)|\ \ge\ L(N):=e_0^{\mathsf T}Q_{n_1}TQ_{n_2}T\cdots TQ_{n_q}e_0 .
\end{equation}
It remains to bound $L(N)$ from below. We use the following bounds from
the proof of Theorem~\ref{thm:pure-asymptotic}, valid for
$n=512\cdot2^j$ with $j\ge0$, where $D=10^{-15}$ and
$S=8.0002\cdot10^{-15}$:
\begin{equation}\label{eq:recorded}
\begin{gathered}
 \|u_n\|_z\le8,\qquad \delta_n\le D2^{-j},\qquad
 |\mu_n-r|\le16S2^{-j},\\
 \|u_n-u_\infty\|_z\le S2^{-j},\qquad \|u_n-u_{512}\|_z\le S,
\end{gathered}
\end{equation}
together with $\|u_\infty\|_z\le8$ and $r\ge2$.

For every $1\le s\le511$, define a nonnegative integer vector $x_s$
recursively by
\[
 x_{2^k}=Q_{2^k}e_0,\qquad
 x_{2^k+t}=Q_{2^k}T x_t\quad(1\le t<2^k),\qquad 0\le k\le8.
\]
Thus $x_s$ is the product of the boundary matrices corresponding to
the descending binary expansion of $s$, with $T$ between consecutive
factors, applied to $e_0$.

Let $p$ be the number of blocks of size at least $512$, let
$s=N-(n_1+\cdots+n_p)<512$, and suppose first that $p\ge1$. For
$i\le p$ write $n_i=512\cdot2^{j_i}$, $u_i=u_{n_i}$, $C_i=C_{n_i}$,
$\gamma_i=\|C_i\|_z$, and for $i<p$ put
$\nu_i=u_i^{\mathsf T}Tu_{i+1}$. Consider
the row vectors $w_k=e_0^{\mathsf T}P_{n_1}T\cdots TP_{n_k}$. Since
$P_{n_i}=u_iu_i^{\mathsf T}+C_i$ and $e_0^{\mathsf T}C_1=0$, we can
write $w_k=c_ku_k^{\mathsf T}+g_k^{\mathsf T}$ with $c_1=1$, $g_1=0$,
and
\[
 c_{k+1}=c_k\nu_k+g_k^{\mathsf T}Tu_{k+1},\qquad
 g_{k+1}^{\mathsf T}=w_kTC_{k+1}.
\]
By~\eqref{eq:kernel-bounds} and~\eqref{eq:recorded},
$|g_k^{\mathsf T}Tu_{k+1}|\le8\|g_k\|_z$ and
$\|g_{k+1}\|_z\le(8c_k+\|g_k\|_z)\gamma_{k+1}$. Moreover,
$\nu_k\ge T_{00}+T_{11}=2$ because $u_i(0)=u_i(1)=1$. Induction on $k$ therefore gives $c_k>0$ and $\|g_k\|_z\le5\gamma_kc_k$
for $1\le k\le p$, together with
\[
 c_{k+1}\ge c_k\nu_k(1-20\gamma_k)\qquad(1\le k<p);
\]
indeed, the bound on $\|g_k\|_z$ implies the lower bound on $c_{k+1}$,
hence $c_{k+1}\ge1.99\,c_k$, and then the bound on $\|g_{k+1}\|_z$. Next,
\[
 |\nu_k-r|\le|(u_k-u_\infty)^{\mathsf T}Tu_{k+1}|
 +|u_\infty^{\mathsf T}T(u_{k+1}-u_\infty)|
 \le8S(2^{-j_k}+2^{-j_{k+1}}),
\]
so $\nu_k\ge r\bigl(1-4S(2^{-j_k}+2^{-j_{k+1}})\bigr)$. Since the $j_i$
are distinct, $\sum_i2^{-j_i}\le2$, and therefore
\begin{equation}\label{eq:cp}
 c_p\ge r^{p-1}(1-16S)(1-40D),\qquad \|g_p\|_z\le5Dc_p .
\end{equation}
Similarly, \eqref{eq:telescope} and~\eqref{eq:recorded} give
$d_n\ge\Lambda^n/(r+16S2^{-j})\ge r^{-1}\Lambda^n(1-8S2^{-j})$ for
$n=512\cdot2^j$, hence
\begin{equation}\label{eq:dprod}
 d_{n_1}\cdots d_{n_p}\ge r^{-p}\Lambda^{N-s}(1-16S).
\end{equation}

If $s=0$, then $L(N)=d_{n_1}\cdots d_{n_p}\,(c_p+g_p(0))$,
and~\eqref{eq:cp}, \eqref{eq:dprod}, and $A=1/r$ give
\[
 L(N)\ge A\Lambda^N(1-16S)^2(1-40D)(1-5D)\ge(1-10^{-12})A\Lambda^N .
\]
If $s\ge1$, its binary expansion gives
$x_s=Q_{n_{p+1}}T\cdots TQ_{n_q}e_0$. Then
$L(N)=d_{n_1}\cdots d_{n_p}\,w_pTx_s$ and,
by~\eqref{eq:kernel-bounds}, \eqref{eq:recorded}, and~\eqref{eq:cp},
\[
 w_pTx_s\ge c_p\bigl(u_p^{\mathsf T}Tx_s-5D\|x_s\|_z\bigr)
 \ge c_p\bigl(u_{512}^{\mathsf T}Tx_s-(S+5D)\|x_s\|_z\bigr).
\]
The bracket in the last expression is positive by the rational
inequalities~\eqref{eq:residue-check} below. We may therefore combine the
lower bounds~\eqref{eq:cp} and~\eqref{eq:dprod} to obtain
\begin{equation}\label{eq:residue}
 L(N)\ge A\Lambda^{N-s}(1-16S)^2(1-40D)
 \bigl(u_{512}^{\mathsf T}Tx_s-(S+5D)\|x_s\|_z\bigr).
\end{equation}
Finally, if $p=0$, then $N=s$ and $L(N)=e_0^{\mathsf T}x_s$.
Let $A_-=0.23761446759846$ and $\Lambda_+=2.2348803163620273$ be
the rational endpoints in~\eqref{eq:certified-asymptotic}. The recursion
for $x_s$, with $Q_1$ as above and $Q_2,Q_4,\ldots,Q_{256}$ determined
by~\eqref{eq:Qstep}--\eqref{eq:Qcorner}, yields, for every $1\le s\le511$,
the exact rational inequalities
\begin{equation}\label{eq:residue-check}
\begin{gathered}
 e_0^{\mathsf T}x_s\ge0.2029\,\Lambda_+^s,\\
 A_-(1-16S)^2(1-40D)\bigl(u_{512}^{\mathsf T}Tx_s-(S+5D)\|x_s\|_z\bigr)
 \ge0.2029\,\Lambda_+^s .
\end{gathered}
\end{equation}
Since $A>A_-$ and $\Lambda<\Lambda_+$, these inequalities, together
with $(1-10^{-12})A>0.2029$, prove~\eqref{eq:all-integer-bound}
in all cases. The remaining claims
follow because $\D(T_N,\sigma)$ is a coherent Condorcet domain by
Theorem~\ref{thm:maximal}, and every coherent domain is peak-pit.
\end{proof}

The constant in Theorem~\ref{thm:all-integers} is not optimised: other
orders of the blocks, or other trees on $N$ leaves, may yield larger
domains.

\subsection{Domain sizes and comparisons}\label{sec:computing}
Evaluating $d_n=Q_n(0,0)$ via~\eqref{eq:Qstep}--\eqref{eq:Qcorner} gives
the exact domain sizes $8$, $168$, $95\,216$, $35\,793\,624\,160$, and
$5\,348\,038\,114\,589\,000\,108\,736$ at $n=4,8,16,32$, and $64$,
respectively. By comparison, the exact formula of Galambos and
Reiner~\cite[Theorem~4]{GR08} gives $105\,884$ linear orders for
Fishburn's alternating scheme at $n=16$ and $14\,059\,397\,560$ at
$n=32$; thus $D_n$ is smaller than Fishburn's domain at $n=16$ but
much larger at $n=32$. Since Labb\'e and Lange~\cite{LL20}
proved that Fishburn's alternating scheme attains the maximum size among
all type~$A$ Cambrian acyclic domains, $D_{32}$ strictly exceeds every member of that class on $32$ alternatives. At $n=16$, the largest domain found by inductive search in~\cite[Table~1]{KMRZ26} has size $131\,536$, larger than both Fishburn's domain and~$D_{16}$.

\subsection{Open questions}\label{sec:open}
Deciding whether $\Lambda$ is algebraic would be interesting. For
constants defined by doubly exponential recurrences this is typically
hard: among the examples of Aho and Sloane~\cite{AS73}, only those with
an exact closed form have been identified.

As we have noted, the simple alternating spin assignment does not always
produce the largest domain. Investigating whether other ordered binary
trees or leaf-spin assignments yield a strictly larger exponential growth
rate, or an improved multiplicative factor, remains an interesting open
problem.

\section*{Acknowledgements}
B.Z. receives support from the UK Engineering and Physical Sciences Research Council (EP/X012603/2).

\section*{Declaration of competing interest}
The authors have no competing interests to declare.

\section*{Formal verification and AI use}
All three parts of Theorem~\ref{thm:main}, including the certified
numerical bounds, have been formalised and verified in Lean~4.
The formalisation and instructions for reproducing the verification
are provided as supplementary material.
In part~(iii), Lean may bracket the blocks smaller than $512$ differently from the proof of Theorem~\ref{thm:all-integers} and obtains the same existence bound. The modification for $A'$ was verified in the same way. 

ChatGPT and Claude were used to assist in mathematical exploration and in checking arguments and computations. They were also used while
drafting and proofreading the manuscript. Moros's original construction
was found in collaboration with an AI agent. The authors take
responsibility for the content of the paper.

\bibliographystyle{elsarticle-num}
\bibliography{ref}

\end{document}